\documentclass[12pt,reqno]{amsart}
\usepackage{booktabs}
\usepackage{array}

\usepackage{tikz}
\usetikzlibrary{positioning}

\makeatletter
\def\l@subsection{\@tocline{2}{0pt}{2pc}{6pc}{}}
\makeatother

\usepackage{comment}

\usepackage{amsmath}
\usepackage{amssymb}
\usepackage{mathtools}
\usepackage{amsmath}
\usepackage{amssymb}
\usepackage{latexsym}
\usepackage{amsopn}
\usepackage{amsthm}
\usepackage{url}
\usepackage{multicol}

\usepackage[
  paperwidth=192mm,
  paperheight=262mm,
  hmargin=13.7mm,
  vmargin=19mm,
  headsep=12pt,
  footskip=12pt
]{geometry}

\usepackage{graphicx}
\graphicspath{ {./images/}}

\usepackage{tikz}
\usetikzlibrary{positioning}

\usepackage{accents}

\def\underTilde#1{{\baselineskip=0pt\vtop{\hbox{$#1$}\hbox{$\sim$}}}{}}

\def\bPi{\underTilde{\Pi}}
\def\bDelta{\underTilde{\Delta}}

 \newtheorem{thm}{Theorem}
 
 \newtheorem{lem}[thm]{Lemma}

\newtheorem*{theorem1}{Theorem A}
\newtheorem*{theorem2}{Theorem B}
\newtheorem*{theorem3}{Theorem C}

\newtheorem*{cor1}{Corollary}

\newtheorem{prop}[thm]{Proposition}

\theoremstyle{definition}
\newtheorem{defn}[thm]{Definition}

\newtheorem{rem}[thm]{Remark}

\theoremstyle{remark}

 \numberwithin{equation}{section}

\makeatletter
\renewcommand\thepart{\Roman{part}}

\renewcommand\part[1]{%
  \cleardoublepage
  \refstepcounter{part}%
  \addcontentsline{toc}{part}{Part \thepart: #1}%
  \begin{center}
    \bfseries\Large Part \thepart\\[1ex]
    \bfseries #1
  \end{center}
  \vspace{2em}
}
\makeatother

\begin{document}


\title{The Epistemic Representation Principle}

\author{Stuart Zoble \\ December 22, 2026}

\thanks{{\em Acknowledgments.}  We thank Adam Brandenburger for many illuminating discussions about game theory over the years.}
\thanks{This paper reworks and develops material from the 2025 preprint \cite{Zoble}.}

\address{Department of Mathematics, Albert Nerken School of Engineering, The Cooper Union for the Advancement of Science and Art, New York City}
\email{szoble@gmail.com \\ stuart.zoble@cooper.edu}


\begin{abstract}   \sloppy We propose the Epistemic Representation Principle (ERP), according to which strategic solutions admit epistemic representations.  We formulate this general principle of strategic--epistemic equivalence in the framework of interactive epistemics. Formally, for every pair $\mathrm{E}$ of relations between strategies and beliefs on underlying Polish spaces, a strategy belongs to a mutually $\mathrm{E}$-justified rectangle if and only if it can be played at a state where $\mathrm{E}$ holds and is common belief. We show that ERP is equivalent over ZF + DC to the Measurable Uniformization Principle (MUP) and to the Measure Extension Axiom (MEA), both consequences of the Axiom of Determinacy (AD).  We show that $\mathsf{ERP}$ for coanalytic relations implies the Lebesgue measurable of $\bDelta^1_2$ sets and so fails in $\mathsf{L}$.  We also show that the Continuum Hypothesis (CH) implies that ERP fails for universally measurable relations.  We discuss two paradigmatic applications to game theory, showing how  correlated equilibrium, Aumann's classic generalization of Nash equilibrium, and rationalizability, admit epistemic representations in terms of rationality and common belief in rationality under ERP.  \end{abstract}


\maketitle




\section{Introduction}

We propose a principle that expresses, in an abstract form, the idea that every strategic solution should admit an epistemic explanation.  It requires that whenever a strategy can be justified by mutually supporting conjectures about the behavior of players, each satisfying some criterion $\mathrm{E}$, it can also be justified by a coherent hierarchy of beliefs at a state where $\mathrm{E}$ holds and is common belief.  

\begin{defn}[$\mathsf{ERP}$]  The Epistemic Representation Principle $\mathsf{ERP}$ asserts that for any pair of relations $\mathrm{E}$ between strategies and beliefs on underlying Polish spaces, if a strategy $s$ belongs to an $\mathrm{E}$-justified strategy rectangle then $s$ is consistent with $\mathrm{E}$ and common belief in $\mathrm{E}$.  That is, $\mathrm{CB(E)} = \mathrm{J(E)}.$
\end{defn}

We show that this principle is a consequence of the axiom of determinancy, and is in fact equivalent to the Measurable Uniformization Principle, the fifth item on the list of regularity properties from Solovay's 1970 paper on Lebesgue measurability.  We also show that it fails for universally measurable relations under the Continuum Hypothesis.  We discuss the implications of this principle for game theory in two paradigmatic cases.  We consider Aumann's (1974) notion of correlated equilibium, and the notion of rationalizability introduced independently by Pearce and Bernheim along with related notions of iterated elimination of strategies.  In each case we look at the relationship between the solution concept and its epistemic foundation.  

Under $\mathsf{ERP}$, there is no explanatory surplus on the strategic side.  Any such explanatory surplus is thus a pathology akin to the existence of a nonmeaurable set.

\subsection{Interactive Epistemics and $\mathsf{ERP}$}
In the framework of interactive epistemics, introduced in \cite{Zoble}, the basic objects of study are pairs $\mathrm{E} =(\mathrm{E}_{\mathrm{1}},\mathrm{E}_{\mathrm{2}})$ of relations 
$$\mathrm{E}_{\mathrm{1}} \subseteq X_1 \times \Delta(X_2) \qquad \mbox{ and } \qquad \mathrm{E}_{\mathrm{2}} \subseteq X_2 \times \Delta(X_1),$$ where $X_1,X_2$ are Polish spaces, and each $\Delta(X_i)$ is the Polish space of Borel probability measures on $X_i$, which we call relations between strategies and beliefs.  Intuitively, $(s,\mu) \in \mathrm{E}_{\mathrm{i}}$ means the belief $\mu$ about the other player justifies the choice of $s$ by player $i$.  We studied the maximum $\mathrm{E}$-justified strategy rectangle $$\mathrm{J(E)} = \mathrm{J}_{\mathrm{1}}\mathrm{(E)} \times \mathrm{J}_{\mathrm{2}}\mathrm{(E)} \subseteq X_1 \times X_2,$$ which can be obtained by iterative elimination of non-$\mathrm{E}$-justified strategies, as well as the strategies $$\mathrm{CB(E)} = \mathrm{CB}_{\mathrm{1}}\mathrm{(E)} \times \mathrm{CB}_{\mathrm{2}}\mathrm{(E)} \subseteq X_1 \times X_2,  $$ that are consistent with $\mathrm{E}$ and common belief in $\mathrm{E}$, defined using the universal type structures $T_i$ built over $X_1,X_2$, and the type homeomoprhisms 
$$\lambda_i: T_i \rightarrow \Delta(X_j \times T_j).\footnote{See Definition 7 below based on Brandenburger and Dekel \cite{brand}.  Here we have adopt convention that when $i$ is used to index a player, $j$ will represent the other player.}$$ 
We observed that $\mathrm{CB(E)}$ is itself 
$\mathrm{E}$-justified so that $$\mathrm{CB(E)} \subseteq \mathrm{J(E)}$$ always holds (see Lemma 8 below).  The reverse inclusion asserts the existence of a witnessing type, or coherent hierarchy of beliefs, for any strategy contained in an $\mathrm{E}$-justified rectangle.

We proved the Type Lift Lemma in \cite{Zoble} providing a sufficient condition for equality $\mathrm{CB(E)} = \mathrm{J(E)}$ in terms of universally measurable $\mathrm{E}$-self-supported measure assignments, and we established fragments of $\mathsf{ERP}$ for classes of relations under various determinacy hypothesis, using normed induction and measurable uniformization from the Second Periodicity Theorem in case (2) below.

\begin{enumerate}
    \item $\mathsf{ERP}$ holds for analytic relations.
    \item  $\mathsf{PD}$ implies $\mathsf{ERP}$ holds for projective relations.
    \item $\mathsf{AD}_{\mathbb{R}}$ implies $\mathsf{ERP}$.
\end{enumerate}

We sketch the proof of the global result (3).  Under $\mathsf{AD}_{\mathbb{R}}$, every subset of every Polish space is universally measurable, and every relation on Polish spaces can be uniformized.  By definition $\mathrm{J(E)}$ is $\mathrm{E}$-justified, meaning $\mathrm{J}_{\mathrm{i}}\mathrm{(E)}$ is the projection on $X_i$ of the relation $$\{ (s,\mu) \ | \ s \in \mathrm{J}_{\mathrm{i}}\mathrm{(E)} \wedge (s,\mu) \in \mathrm{E}_{\mathrm{i}} \wedge \mu(\mathrm{J}_{\mathrm{j}}\mathrm{(E)}) = 1\}.$$
 Letting $\mu^i$ be a uniformization of the relation above we conclude that each $\mu^i$ is total on $\mathrm{J}_{\mathrm{i}}\mathrm{(E)}$ and universally measurable.  By the Type Lift Lemma then there is $$t^i:\mathrm{J}_{\mathrm{i}}\mathrm{(E)}  \rightarrow T_i$$ such that for each $i$ and $s \in \mathrm{J}_{\mathrm{i}}\mathrm{(E)} $, $$\mbox{marg}_{X_j}(\lambda_i(t^i(s))) = \mu^i(s) \mbox { and } \lambda_i(t^i(s))(\mbox{graph}(t^j))= 1.$$ A straightforward induction for both players simultaneously establishes $$(s, t^i(s)) \in \mathrm{CB}^{\mathrm{n}}_{\mathrm{i}}\mathrm{(E)})$$ for $n \geq 1$ and $s \in \mathrm{J}_{\mathrm{i}}\mathrm{(E)}$. Thus $\mathrm{J(E)} \subseteq \mathrm{CB(E)}.$ 

\subsection{Statement of Results}
This $\mathsf{AD}_{\mathbb{R}}$ argument for $\mathsf{ERP}$ used full uniformization.  The main theorem of this paper is that almost everywhere unformization suffices, and that in fact $\mathsf{ERP}$ is equivalent to a global almost everywhere unformization principle $\mathsf{MUP}$.  We will further show that this is equivalent to a measure extension axiom $\mathsf{MEA}$.  Thus  $\mathsf{ERP}$ is a consequence of $\mathsf{AD}$ and holds in the Solovay model along with the other regularity properties, and in fact implies Lebesgue measurability of all sets of reals.

\begin{defn}[$\mathsf{MUP}$]  The Measurable Uniformization Principle $\mathsf{MUP}$ asserts that for any relation $R \subseteq 2^{\omega} \times 2^{\omega}$ with full projection there is a Borel map $$f:2^{\omega} \rightarrow 2^{\omega}$$ such  that 
$$\mu(  \{ x \in 2^{\omega} \ | \ (x,f(x)) \in R \} = 1$$ where $\mu$ is the standard coin-flip measure on $2^{\omega}$.
\end{defn}
\begin{defn}[$\mathsf{MEA}$]  The Measure Extension Axiom $\mathsf{MEA}$ asserts that for any relation $A \subseteq X \times Y$, where $X$ and $Y$ are Polish, and measure $\mu \in \Delta(X)$ with $$\mu( \mbox{proj}_{X}(A) ) = 1$$ there is $\nu \in \Delta(X \times Y)$ with $\nu(A) = 1$ and $\mu = \mbox{marg}_{X}(\nu)$.  \end{defn}

\begin{theorem1}  Working in $\mathsf{ZF + DC}$ the following are equivalent:
\begin{enumerate}
    \item The Epistemic Representation Principle $\mathsf{ERP}$
    \item The Measurable Uniformization Principle $\mathsf{MUP}$ 
    \item The Measure Extension Axiom $\mathsf{MEA}$
\end{enumerate}
\end{theorem1}

\begin{cor1}  $\mathsf{AD}$ implies $\mathsf{ERP}$
\end{cor1}

\begin{cor1}  $\mathsf{ERP}$ is equiconsistent with an inaccessible cardinal.
\end{cor1}
\begin{proof}  That $\mathsf{AD}$ implies $\mathsf{ERP}$ follows directly from \cite{measuregame}. For the equiconsistency, $\mathsf{MUP}$ holds in the Solovay model so that the consistency of $\mathsf{ZFC}$ plus an inaccessible cardinal implies the consistency of $\mathsf{ZF + DC + ERP}$.  On the other hand $\mathsf{MUP}$ and hence $\mathsf{ERP}$ implies $\mathsf{LM}$ (see Proposition 9), the statement that all sets of reals are Lebesgue measurable, so the consistency of $\mathsf{ZFC}$ plus there is an inaccessible cardinal follows from the consistency of $\mathsf{ZF + DC + ERP}$ by a theorem of Shelah. \end{proof}

\begin{theorem2}  $\mathsf{ERP}$ fails in $\mathsf{L}$.
\end{theorem2}

We actually show $\mathsf{ERP}(\bPi^1_1)$ implies that $\bDelta^1_2$ sets are Lebesgue measurable. On the other hand, $\bPi^1_3$-determinacy implies $\mathsf{ERP}(\bPi^1_1)$.  We do not know what the consistency strength of $\mathsf{ERP}(\bPi^1_1)$ is, or whether it is implied by analytic determinacy.  The issue is the complexity of the set $\mathrm{J(E)}$.  

\begin{theorem3}  $\mathsf{ERP}$ for universally measurable relations fails under $\mathsf{CH}$.
\end{theorem3}

\section{Implications for Game Theory} We illustrate the implications of the Epistemic Representation Principle for games in two paradigmatic cases. In the first we consider the epistemic justification of individual strategies, and in the second the epistemic justification of probability distributions over strategy profiles.  In both cases $\mathsf{ERP}$ reconciles the strategic and epistemic formulations of well-studied game-theoretic solution concepts.

Throughout, we assume that $G = (\pi_1,\pi_2)$ is a game with bounded, universally measurable payoffs and Polish strategy spaces $X_1$ and $X_2$, with $X = X_1 \times X_2$.  

First, consider the following strategic--epistemic equivalences for a strategy $s \in X_i$:

\begin{enumerate}
    \item[(BR)] $s$ is rationalizable if and only if 
  it is consistent with rationality and common belief in rationality,
  \item[(BU)] $s$ is iteratively belief undominated if and only if it consistent with belief undominatedness and common belief in belief undominatedness, and 
    \item[(BA)] $s$ is iteratively belief admissible if and only if it consistent with belief admissibility and common belief in belief admissibility.
\end{enumerate}

\noindent These simply express the equality 
$$\mathrm{CB(E)} = \mathrm{J(E)}$$
where $\mathrm{E}$ is one of the following three relations between strategies and beliefs:

\begin{enumerate}

\item[(BR)] The Best Response Relation: $$\mathrm{BR}_{\mathrm{i}}\mathrm{(G)} = \{ (s, \mu) \ | \ \forall t \in X_i  \ \pi_i(s,\mu) \geq \pi_i(t,\mu) \} \subseteq  X_i \times \Delta(X_j)$$
\item[(BU)] The Belief Undominated Relation: $$\mathrm{BU}_{\mathrm{i}}\mathrm{(G)} = \{ (s, \mu) \ | \ \forall \nu \in \Delta(X_i) \ \mu( \{t \ | \ \pi_i(s,t) \geq \pi_i(\nu,t) \}) > 0\} \subseteq X_i \times \Delta(X_j), $$
\item[(BA)] The Belief Admissible Relation:
$$
\begin{gathered}
\mathrm{BA}_{\mathrm{i}}\mathrm{(G)} = 
\{(s,\mu) \ | \ \forall \nu \in \Delta(X_i) \ \  
(\mu( \{ t \in X_j \ | \ \pi_i(s,t) \leq \pi_i(\nu,t) \} = 1 \\ 
\Rightarrow \mu( \{ t \in X_j \ | \ \pi_i(s,t) = \pi_i(\nu,t) \} = 1) \}\subseteq X_i \times \Delta(X_j).
\end{gathered}
$$
\end{enumerate}
In fact, for continuous games, $\mathrm{J(BU(G))}$ is equal to the iteratively undominated strategies $\mathrm{IU(G)}$.  The strategic--epistemic equivalences above could be viewed as a general extension of the fundamental theorem of epistemic game theory, particularly the first one, and all hold under $\mathsf{ERP}$ (see The Language of Game Theory \cite{brand2}, as well as \cite{perea} and \cite{dekel}).

For a second case study, consider the following properties of a strategy prior $P \in \Delta(X)$:

\begin{enumerate}
    \item[(a)] $P$ is deviation stable (a correlated equilibrium),
    \item[(b)] $P$ is induced by a Nash equilibrium of a private-signal augmentation of $G$
    \item[(c)] $P$ is conditionally rational     
    \item[(d)] $P$ is the strategy marginal of a common state space prior concentrating on states at which rationality and common belief in rationality hold.
\end{enumerate}

The first two properties give strategic formulations of correlated equilibrium, while the last two are epistemic formulations.  Following Aumann (1974, 1987)
we take deviation stability as the definition of a correlated equilibrium.  Recall that a common prior $P\in\Delta(X)$ is
deviation stable if, for each \(i\) and every universally
measurable (equivalently Borel) map $$d:X_i\to X_i,$$
\[
  \int_X \pi_i(s,t)\,dP(s,t)
  \geq
  \int_X \pi_i(d(s),t)\,dP(s,t),
\]
\noindent That is, there are no profitable deviations.
The equivalence of (a) and (b) is standard (see for example \cite{hartmascolell}).  

For the epistemic conditions, recall that $P$ is conditionally rational (see \cite{zoble2}) if $s$ is a best response to $\mu^i(s)$ for all $s$ in a set of $P_i$-measure one where $$\mu^i:X_i \rightarrow \Delta(X_j)$$ is any disintegration of $P$ and $$P_i = \mbox{marg}_{X_i}(P)$$ is the marginal for player $i$. The equivalence of (c) and (d) is established in \cite{zoble2} where the Type Lift Lemma is used to construct a common state space prior concentrating on rational states (equivalently states at which rationality and common belief in rationality hold) from a conditionally rational strategy prior.  Conditional rationality immediately implies deviation stability, though the converse can fail even for analytically measurable payoffs (and in fact deviation stable priors may fail to concentrate on epistemically justified strategies).

The principle $\mathsf{MUP}$, which is shown here to be equivalent to $\mathsf{ERP}$, is used in \cite{zoble2} to show that any deviation stable common strategy prior is conditionally rational thus reconciling the four properties on the list.  

In conclusion, the same principle that provides an epistemic justification for every rationalizable strategy also provides an epistemic justification for every correlated equilibrium.  

\begin{table}[ht]
\centering
\renewcommand{\arraystretch}{1.4}
\begin{tabular}{
    >{\raggedright\arraybackslash}m{0.43\textwidth}
    >{\raggedright\arraybackslash}m{0.43\textwidth}}
\toprule
\textbf{Strategic} & \textbf{Epistemic} \\
\midrule
Mutually supporting conjectures
& Coherent hierarchies of beliefs \\

$\mathrm{J(E)}$ & $\mathrm{CB(E)}$ \\
\midrule
Rationalizability
& Rationality and Common Belief in Rationality \\
\midrule
Iterated Belief Dominance & Undominatedness and Common Belief in Undominatedness \\
\midrule
Iterated Belief Admissibility & Belief Admissibility and Common Belief in Belief Admissibility \\
\midrule
Nash Equilibrium of Signal-Augmented Game
& Strategy marginal of a common prior
concentrating on rational states \\

Deviation Stable Prior 
& Conditionally Rational Prior \\
\bottomrule \\
\end{tabular}
\caption{Strategic and epistemic perspectives.}
\end{table}

\section{Preliminaries}  

Throughout $X_1$ and $X_2$ will be Polish spaces, and we identify Borel probability measures with their completions.  We adopt the convention that when $i$ is used to index a player, $j$ will represent the other player. We use the universal type structure from Brandenburger and Dekel \cite{brand}, consisting of Polish spaces $T_i$, called the universal type spaces, and homeomorphisms $$\lambda_i:T_i \rightarrow \Delta(X_j \times T_j).$$   A type $t$ is a coherent hierarchy of beliefs, and $\lambda_{i}(t)$ represents these beliefs as a single belief over the other player's strategy and type.  

\begin{defn}[Relations between strategies and beliefs] We call a pair $\mathrm{E} = (\mathrm{E}_{\mathrm{1}}, \mathrm{E}_{\mathrm{2}})$ with each $$\mathrm{E}_{\mathrm{i}} \subseteq X_i \times \Delta(X_j)$$ a pair of relations between strategies and beliefs.  A product $$A_1 \times A_2 \subseteq X_1 \times X_2$$ is $\mathrm{E}$-justified if for every $i$ and $s \in A_i$ there is $\mu \in \Delta(X_j)$ such that $(s,\mu) \in \mathrm{E}_{\mathrm{i}}$ and $\mu(A_j) = 1$.   \end{defn}

\begin{defn}[The maximal justified rectangle]  We define $$\mathrm{J}_1(\mathrm{E}) = \bigcup \{ A_1 \ | \ \exists A_2 \ A_1 \times A_2 \mbox{ is } \mathrm{E}\mbox{-justified} \},$$
and similarly for player $2$.  We set $$\mathrm{J}\mathrm{(E)} = \mathrm{J}_{\mathrm{1}}\mathrm{(E)} \times \mathrm{J}_{\mathrm{2}}\mathrm{(E)} \subseteq X_1 \times X_2.$$  \end{defn}

\begin{lem} $\mathrm{J}\mathrm{(E)}$ is the maximal  $\mathrm{E}$-justified rectangle and is obtained by transfinite iterated deletion of non-$\mathrm{E}$-justified strategies.  \end{lem}

\begin{proof}  It is immediate that $\mathrm{J}\mathrm{(E)}$ is $\mathrm{E}$-justified and contains every $\mathrm{E}$-justified rectangle.  
We define $\mathrm{J}_i^{0}(\mathrm{E})  = X_i$ for each $i$, and $$\mathrm{J}_i^{\alpha+1}(\mathrm{E}) = \{ s \in \mathrm{J}_i^{\alpha}(\mathrm{E})  \ | \ \exists \mu \in \Delta(X_j) \ (s,\mu) \in \mathrm{E}_i \wedge \mu(\mathrm{J}_j^{\alpha}(\mathrm{E}) ) = 1\}, $$ taking intersections at limit ordinals.  This process stabilizes (no further eliminations for either player) in an $\mathrm{E}$-justified rectangle, by definition.  Conversely, an easy induction shows that the strategies belonging to either factor of $\mathrm{J}\mathrm{(E)}$ survive every elimination round.  Hence the iteration stabilizes at $\mathrm{J}\mathrm{(E)}$.  \end{proof}

\begin{defn}[Common Belief] We define 
$$\mathrm{CB}_i^1\mathrm{(E)} = \{ (s,t) \in X_i \times T_i \ | \ (s,\mbox{marg}_{X_j}(\lambda_i(t))) \in \mathrm{E}_{\mathrm{i}}   \},$$ and set 
$$\mathrm{CB}^{\mathrm{n+1}}_{\mathrm{i}}\mathrm{(E)} = \{ (s,t) \in \mathrm{CB}^{\mathrm{n}}_{\mathrm{i}}\mathrm{(E)} \ | \ \lambda_i(t)(\mathrm{CB}^{\mathrm{n}}_{\mathrm{j}}\mathrm{(E)}) = 1\}, $$ and $$\mathrm{CB}_{\mathrm{i}}\mathrm{(E)} = \mbox{proj}_{X_i}( \bigcap_{n > 0} \mathrm{CB}^{\mathrm{n}}_{\mathrm{i}}\mathrm{(E)}).$$  We set $$\mathrm{CB}\mathrm{(E)} =  \mathrm{CB}_{\mathrm{1}}\mathrm{(E)}\times \mathrm{CB}_{\mathrm{2}}\mathrm{(E)} \subseteq X_1 \times X_2$$ and refer to these as the strategies consistent with $\mathrm{E}$ and common belief in $\mathrm{E}$. \end{defn}

\begin{lem}  For a pair of relations $\mathrm{E}$ between strategies and beliefs $$\mathrm{CB(E)} \subseteq  \mathrm{J(E)}.$$
\end{lem}
\begin{proof}  Suppose $s \in \mathrm{CB}_{\mathrm{i}}\mathrm{(E)}$.  Then $$\mu (\mathrm{CB}_{\mathrm{j}}\mathrm{(E)}) = 1$$ and $(s,\mu) \in \mathrm{E}_{\mathrm{i}}$ where $\mu = \mbox{marg}_{X_j}(\lambda_i(t))$ for some $t$ with 
$$(s,t) \in  \bigcap_{n > 0} \mathrm{CB}^{\mathrm{n}}_{\mathrm{i}}\mathrm{(E)}. $$ 
To see this let $B \subseteq \bigcap_{n > 0} \mathrm{CB}^{\mathrm{n}}_{\mathrm{j}}\mathrm{(E)}$ be Borel so that $\lambda_i(t)(B) = 1$. Thus $\mbox{proj}_{X_j}(B) \subseteq \mathrm{CB}_{\mathrm{j}}\mathrm{(E)}$ is analytic and 
$\mu(\mbox{proj}_{X_j}(B)) = 1$ hence $\mu(\mathrm{CB}_{\mathrm{j}}\mathrm{(E)}) = 1.$
As $s$ was arbitrary we conclude that 
$\mathrm{CB(E)}$ is an $\mathrm{E}$-justified rectangle.  \end{proof}

\section{MUP and MEA}

We stated $\mathsf{MUP}$ in Definition 2 in its simplest form but it comes at no cost. Standard arguments show that it extends to arbitrary Polish spaces and relations without full projection.  $\mathsf{MEA}$ was inspired by a paper of Lubin \cite{lubin} establishing it for analytic relations as a consequence of the Jankov-von Neumann measurable selection theorem. 

\begin{prop} $\mathsf{MUP}$ is equivalent to the following assertion.  Let $X,Y$ be Polish, $A \subseteq X \times Y$, and $\nu \in \Delta(X)$ with $\nu(\textnormal{proj}_X(A)) > 0$.  Then there is a Borel map $f: X \rightarrow Y$ such that $$\nu( \{x \in \textnormal{proj}_X(A)\ | \ (x,f(x)) \notin A \}) = 0.$$
\end{prop}

\begin{proof}  For the nontrivial direction, by adding $(X \setminus \mbox{proj}_X(A)) \times Y$ we may assume $A$ has full projection.  We can use $\mathsf{DC}$ to make selections on a countable set of atoms of $\nu$, so we may assume that $\nu$ is atomless.  By the measure isomorphism theorem 
there is measure-preserving Borel isomorphism $h$ from $(X,\nu)$ to $(2^{\omega},\mu)$.  Similarly, we may us a Borel surjection $g:2^{\omega} \rightarrow Y$.  Applying $\mathsf{MUP}$ to $$\{ (x,z) \in 2^{\omega} \times 2^{\omega} \ | \ (h(z),g(z)) \in A \} $$
gives a Borel map $u$ and $f = g \circ u \circ h^{-1}$ is the desired map.\end{proof}

\begin{prop} $\mathsf{MUP}$ implies $\mathsf{LM}$
\end{prop}
\begin{proof} Let $A \subseteq X$ with $X$ Polish, and let $\nu \in \Delta(X)$ be arbitrary.  Applying Propositon 9 to the graph of the characteristic function of $A$, $\mbox{graph}(\chi_{A})$, gives a Borel function that agrees with it on a set of $\nu$-measure one.  Thus the symmetric difference of $A$ and a Borel set is a $\nu$-null set, so $A$ is universally measurable as $\nu$ was arbitrary. \end{proof}

\begin{prop} $\mathsf{MEA}$ is equivalent to $\mathsf{MUP}$.  \end{prop}

\begin{proof}
Assume $\mathsf{MEA}$ and let $A \subseteq X \times Y$ have full projection where $X=Y=2^\omega$.  Let $\mu$ be the coin-flip measure. There is
$\nu \in \Delta(X \times Y)$ with $\nu(A)=1$ and
$\mbox{marg}_X(\nu)=\mu$.  Choose a Borel set
$D \subseteq A$ with $\nu(D)=1$.  Then
$\mathrm{proj}_X(D)$ is analytic and has full $\mu$-measure.  By the Jankov-von Neumann Theorem, $D$ has a universally measurable uniformization which is Borel on a Borel set $B$ of full $\mu$-measure.  We can extend it by a constant value outside of $B$ to get the desired Borel map.  Conversely, assume $\mathsf{MUP}$. By Proposition 3 thereis a Borel map $f:X \rightarrow Y$ and a Borel set
$B \subseteq X$ of full $\mu$-measure such that
$\mathrm{graph}(f \upharpoonright B) \subseteq A$. Let
$$\nu=(\mbox{id}_X,f)_*\mu.$$
Then $\mbox{marg}_X(\nu)=\mu$ and
$\mbox{graph}(f\upharpoonright B)$ is a Borel subset of $A$ with $\nu(A)=1$.
\end{proof}

\section{Proof of Theorem A and B}
We use $\mathsf{MUP}$ to build coherent sequences of 
measures witnessing $\mathsf{ERP}$.  Because $\mathrm{CB(E)}$ is stated as global condition (Definition 7), we need a local version that can be established as part of the construction, the details of which can be found in the Appendix.

\begin{prop}  $\mathsf{MUP}$ implies $\mathsf{ERP}$.
\end{prop}
\begin{proof}  We set $L_i^0 = \mathrm{J}_{\mathrm{i}}\mathrm{(E)}$ for each $i$.
The relation 
$$L_i^1 = \{ (s,\mu) \ | \ (s,\mu) \in E_i \wedge s \in A_i \wedge \mu(J_j(E)) = 1 \}$$
satisfies $$\mbox{proj}(L_i^1) = \mathrm{J}_{\mathrm{i}}\mathrm{(E)} = L_i^0.$$ 
For each $(s,\mu) \in L_i^1$ we can lift $\mu$ to $$\nu = (\mbox{id}_{X_j},u)_\ast \mu  \in \Delta(X_j \times \Delta(X_i))$$ where $u:X_j \rightarrow \Delta(X_i)$ is a Borel map given by $\mathsf{MUP}$ which uniformizes $L_j^1$ on a set of $\mu$-measure one.  We define $L_i^2$ to be the set of all such $(s,\mu,\nu)$. Continuing in this fashion, we will inductively define $L^{n+1}_i$ to be the set of $(s,\mu_1,...,\mu_{n+1})$ such that  $(s,\mu_1,...,\mu_{n}) \in L^{n}_i$,  $$\mu_{n+1}(L_j^{n}) = 1, \mbox{ and } \mbox{marg}_{X_j^{n-1}} (\mu_{n+1}) = \mu_{n}.$$  The key point is that every element of $L_i^n$ has an extension in $L_i^{n+1}$, that is we establish inductively for both players that $$\mbox{proj}_{X_i^{n-1}}(L_i^n) = L_i^{n-1}.$$
\noindent For $n\geq 1$, define the relation
$$F_j^n =
\{(x,\nu)\in X_j^{n-1} \times \Delta(X_i^{n-1})
\ | \  (x,\nu)\in L_j^n \}, $$
where $(x,\nu)$ on the right denotes concatenation.
The inductive extension property gives
$$\mathrm{proj}_{X_j^{n-1}}(F_j^n)=L_j^{n-1}.$$
Given $(s,\mu_1,\ldots,\mu_n)\in L_i^n$, we have
$\mu_n(L_j^{n-1})=1$.  $\mathsf{MUP}$ supplies a Borel map
$$u:X_j^{n-1}\rightarrow\Delta(X_i^{n-1})$$
such that $(x,u(x))\in F_j^n$ for $\mu_n$-almost every $x$.
Setting
$$\mu_{n+1}=(\mathrm{id}_{X_j^{n-1}},u)_*\mu_n$$
therefore gives the required extension.  Inductively we have $$L_i^n \subseteq ( \mathrm{J}_{\mathrm{i}}\mathrm{(E)} \times H_i^n) \cap \mathrm{CB(E)}_i^{*,n},$$ so $\mu_{n+1}(L_j^n) = 1$ implies that $\mu_{n+1} (\mathrm{J}_{\mathrm{i}}\mathrm{(E)} \times H_i^n) = 1$ and $\mu_{n+1}(\mathrm{CB}_i^{*,n}(E)) = 1$.  Together with the marginal consistency condition (see Remark A3) this first condition gives hereditary coherence, while the second enforces belief in $E$ at the next level (see Lemma A4).  Thus any branch through these extensions satisfies common certainty of coherency and $\mathrm{E}$ and common belief in $\mathrm{E}$, so it follows from $\mathsf{DC}$ that each $s \in  \mathrm{J}_{\mathrm{i}}\mathrm{(E)}$ has a type witnessing $s \in \mathrm{CB}_\mathrm{i}\mathrm{(E)}$.\end{proof}

\begin{theorem1}  Working in $\mathsf{ZF + DC}$, the following are equivalent 
\begin{enumerate}
    \item The Epistemic Representation Principle $\mathsf{ERP}$
    \item The Measurable Uniformization Principle $\mathsf{MUP}$
    \item The Measure Extension Axiom $\mathsf{MEA}.$
\end{enumerate}
\end{theorem1}

\begin{proof} We established the equivalence of (2) and (3) in Proposition 6, and the implication from (2) to (1) in Proposition 14.  We finish the proof the theorem by showing that (1) implies (3).  

So assume $\mathsf{ERP}$.  Let $A \subseteq X \times Y$ as in the statement of $\mathsf{MEA}$ with $\mu \in \Delta(X)$ such that $\mu(\mbox{proj}_X(A)) = 1$.  We want to produce a measure $\nu$ as in the statement of $\mathsf{MEA}$.  We can assume that $X,Y$ are uncountable Polish spaces, by enlarging the spaces and extending $\mu$ by zero if necessary.  Let $h:Y \rightarrow \Delta(X)$ be a Borel isomorphism and let
$$\hat{A} = \{(x,h(y)) \ | \ (x,y) \in A\} \subseteq X \times \Delta(X).$$
Note that $\mbox{proj}_X(A) = \mbox{proj}_X(\hat{A})$.  Let
$$E_i = \hat{A} \cup ((X \setminus \mbox{proj}_X(\hat{A})) \times \Delta(X)).$$

\noindent Suppose there is $\hat{\nu} \in \Delta(X \times \Delta(X))$ with $\hat{\nu}(E_i) = 1$ and $\mbox{marg}_X(\hat{\nu}) = \mu$.  Since $\mu(\mbox{proj}_X(\hat{A})) = 1$, we have
$$\hat{\nu}(\mbox{proj}_X(\hat{A}) \times \Delta(X)) = 1.$$
The intersection of this set with $E_i$ is $\hat{A}$, so $\hat{\nu}(\hat{A}) = 1$.  Thus
$$\nu = (id_X,h^{-1})_{\ast}\hat{\nu}$$
satisfies $\nu(A) = 1$ and $\mbox{marg}_X(\nu) = \mu$.  Explicitly,
$$\nu(S) = \hat{\nu}(\{(x,h(y)) \ | \ (x,y) \in S\})$$
for any Borel $S \subseteq X \times Y$.  Thus it suffices to find such a $\hat{\nu}$.

We regard $X = X_i = X_j$ as the strategy space for players $i$ and $j$, and we have already defined $E_i \subseteq X_i \times \Delta(X_j)$ above.  We define $E_j \subseteq X_j \times \Delta(X_i)$ by
$$E_j = X_j \times \{\mu\}.$$
Every section of $E_i$ is nonempty, and every strategy for player $j$ is justified by $\mu$.  Thus the $$\mathrm{J}_{\mathrm{1}}\mathrm{(E)} = \mathrm{J}_{\mathrm{2}}\mathrm{(E)} = X.$$
By assumption, $\mathsf{ERP}$ holds, so any strategy in $X_j$ must belong to $\mathrm{CB}_{\mathrm{j}}\mathrm{(E)}$
as witnessed by a type $$\delta_j = (\delta_j^1, \delta_j^2,...).$$  The first order condition 
$$\delta_j \in \mathrm{CB}^1_{\mathrm{j}}\mathrm{(E)}$$
gives $\delta_j^1 = \mu$, the second order condition gives $$\delta_j^2(\mathrm{E}_\mathrm{i}) = 1,$$ and coherence gives
$$\mbox{marg}_{X_i}(\delta_j^2) = \mu.$$
Hence $\hat{\nu} = \delta_j^2$ is the desired measure.
\end{proof}

\begin{theorem2}  $\mathsf{ERP}$ for $\bPi^1_1$ relations fails in $\mathsf{L}$.
\end{theorem2}
\begin{proof}  We show $\mathsf{ERP}(\bPi^1_1)$ implies $\bDelta^1_2$ sets are Lebesgue measurable, and hence fails in $\mathsf{L}$ where there is a nonmeasurable $\bDelta^1_2$ set.  So let $A \subseteq 2^{\omega}$ be a $\bDelta^1_2$ set.  There are coanalytic relations $$P_0,P_1 \subset 2^{\omega} \times 2^{\omega}$$ such that $$A = \mbox{proj}_{2^{\omega}}(P_0) \mbox { and } 2^{\omega} \setminus A =\mbox{proj}_{2^{\omega}}(P_1).$$  Let $\mu$ be the standard coin-flip measure and let $$E_1 = X_1 \times \{\mu\} \mbox{ and } E_2 = \{ (x ,\delta_{(i,y)} \ | \ (x,y)  \in P_i\} $$ where $X_1 = \{0,1\} \times 2^{\omega}$ and $X_2 = 2^{\omega}$.  We have $\mathrm{J(E)} = X_1 \times X_2$.  Let $s \in X_1$ and suppose $s$ is consistent with $\mathrm{E}$ and common belief in $\mathrm{E}$ (see Definition 11).
Thus there is $\nu \in \Delta(X_2 \times \Delta(X_1))$ with $\mbox{marg}_{X_2}(\nu) = \mu$ and $\nu(E_2) = 1$.  Thus there is $B \subseteq E_2$ Borel with $\nu(B) = 1$. By Jankov-von Neumann there is universally measurable uniformization of $B$ on $\mbox{proj}_{X_2}(B)$ and $\mu(\mbox{proj}_{X_2}(B)) = 1$.  Thus $A$ is measurable a contradiction.    
\end{proof}

\section{Proof of Theorem C}

\begin{lem} Let $X$ be a Polish space and $\mu \in \Delta(X)$.
Let $A$ be the set of isolated points of $X$. Then there is a
meager Borel set $H$ with $\mu(H) = 1$ if and only if
$\mu(A) = 0$.
\end{lem}

\begin{proof}
See also Lemma 4.1 of \cite{prikry}, adapting Thm. 1.6 of
\cite{oxtoby}. A meager set cannot contain an isolated point
of $X$, so if $\mu(A) > 0$ then no meager set can have full
measure.

For the converse, assume $\mu(A) = 0$. Let
$$D = \{x \in X \ | \ \mu(\{x\}) > 0\}.$$
The set $D$ is countable, and each of its points is
non-isolated in $X$. Thus $D$ is meager, and by the Baire
Category Theorem its complement is dense in $X$. We can
therefore choose $\{p_n \ | \ n < \omega\}$ dense in $X$
with $\mu(\{p_n\}) = 0$ for every $n < \omega$.

Now we can carry out the construction from Oxtoby. For each
$n,k < \omega$, let $U_{n,k}$ be an open neighborhood of
$p_n$ with $\mu(U_{n,k}) < 2^{-n-k-2}$. Such neighborhoods
exist since $\mu(\{p_n\}) = 0$. The desired set is
$$H = \bigcup_{k<\omega}
\left(X \setminus \bigcup_{n<\omega} U_{n,k}\right).$$
For each $k$, the set $\bigcup_{n<\omega} U_{n,k}$ is open
and dense in $X$, so its complement is closed and nowhere
dense. Hence $H$ is meager and Borel. Moreover,
$$\mu(X \setminus H)
\leq \mu\left(\bigcup_{n<\omega} U_{n,k}\right)
\leq 2^{-k-1}$$
for every $k < \omega$, so $\mu(H) = 1$.
\end{proof}

\begin{theorem3} Assume the Continuum Hypothesis. For any nonempty
perfect Polish spaces $X_i$ there are universally measurable
relations $\mathrm{E}_i \subset X_i \times \Delta(X_j)$ such that
$$\mathrm{J(E)} \neq \mathrm{CB(E)},$$ and hence $\mathsf{ERP}$ fails for universally measurable relations.
\end{theorem3}

\begin{proof}
For each $i$, let $\{ H_\alpha^i \ | \ \alpha<\omega_1\}$ enumerate
the meager Borel subsets of $\Delta(X_i)$, and let
$\{ x_\alpha^i \ | \ \alpha<\omega_1 \}$ enumerate $X_i$.  Note that the space $\Delta(X_i)$ is Polish and has no isolated points.  By induction we define
$$f^i: X_i \rightarrow \Delta(X_j)$$
as follows. Let $f^i(x_0^i) \in \Delta(X_j)$ be an atomless
measure, which exists since $X_j$ is a nonempty perfect Polish
space. For each $0 < \alpha < \omega_1$, choose
$$f^i(x_\alpha^i) \notin
\left(\bigcup_{\beta<\alpha} H_\beta^j\right)
\cup \{f^i(x_\beta^i) \ | \ \beta<\alpha\}.$$
This is possible by the Baire Category Theorem, since the
excluded set is meager.

Let $\mathrm{E}_i$ denote the graph of $f^i$. For every
$\alpha < \omega_1$ we have
$$\mathrm{E}_i \cap (X_i \times H_\alpha^j)
\subseteq
\{(x_\beta^i,f^i(x_\beta^i)) \ | \ \beta \leq \alpha\},$$
so this intersection is countable.

Let $\mu \in \Delta(X_i \times \Delta(X_j))$ be atomless,
and let $\eta = \mbox{marg}_{\Delta(X_j)}(\mu)$.
Since $\Delta(X_j)$ has no isolated points, Lemma 13 gives
some $\alpha < \omega_1$ with $\eta(H_\alpha^j)=1$.
Thus $\mu(X_i \times H_\alpha^j)=1$, while
$\mathrm{E}_i \cap (X_i \times H_\alpha^j)$ is countable.
It follows that $\mathrm{E}_i$ has $\mu$-outer measure zero.
Therefore $\mathrm{E}_i$ is universally null and hence
universally measurable.

We now argue that $\mathrm{E}$ is the desired counterexample.
First note that $\mathrm{J(E)}_i = X_i$, which follows
from the fact that each $f^i$ is a total map. We claim that
strategy $x=x_0^i$ is not consistent with
$\mathrm{CB(E)}$. Suppose to the contrary that there
is a type $t(x)$ witnessing that $x$ is consistent with
$\mathrm{CB(E)}$. Then
$$\mbox{marg}_{X_j}\lambda_i(t(x)) = f^i(x),$$
and

$$\lambda_i(t(x))
\left(\{(y,t) \ | \
\mbox{marg}_{X_i}\lambda_j(t)=f^j(y)\}\right) = $$$$
\lambda_i(t(x))(\mathrm{CB(E)}_j^1)
=1.$$

\noindent Let $\psi:X_j \times T_j \rightarrow X_j \times \Delta(X_i)$
be given by
$$\psi(s,t) =
(s,\mbox{marg}_{X_i}\lambda_j(t)),$$
which is continuous, and define
$\nu \in \Delta(X_j \times \Delta(X_i))$ by
$$\nu(S)=\lambda_i(t(x))(\psi^{-1}(S))$$
for Borel sets $S \subseteq X_j \times \Delta(X_i)$.
The pushforward identity also holds for universally
measurable sets, with the measures interpreted in their
completions. Hence $\nu(\mathrm{E}_j)=1$, and since $\psi$
preserves the first coordinate,
$$\mbox{marg}_{X_j}(\nu)=f^i(x).$$

Applying Lemma 13 to $\mbox{marg}_{\Delta(X_i)}(\nu)$,
and using the fact that $\Delta(X_i)$ has no isolated points,
we obtain some $\alpha < \omega_1$ such that
$$\nu(X_j \times H_\alpha^i)=1.$$
Thus $\nu$ concentrates on the countable set
$$\mathrm{E}_j \cap (X_j \times H_\alpha^i),$$
so $\nu$ has a point atom. Its first marginal $f^i(x)$
must therefore also have a point atom, contradicting the
choice of $f^i(x_0^i)$.
\end{proof}

\appendix
\setcounter{thm}{0}
\renewcommand{\thethm}{\thesection\arabic{thm}}
\section{Localization of E and Common Belief in E}

In \cite{Zoble}, Appendix B, we developed the basic theory of the universal type spaces $T_1,T_2$ built over Polish spaces $X_1,X_2$, working from \cite{brand}, and localized common certainty of coherence.  Fix Polish strategy spaces $X_1,X_2$.  
For each $i$ set $X^0_i = X_j$ and for $n>0$ define
$$X^n_i = X^{n-1}_i \times \Delta(X_j^{n-1}).$$
Thus
$$X^n_i = X_j \times \Delta(X_j^0) \times \Delta(X_j^1) \times ... \times \Delta(X_j^{n-1}).$$
We think of $X_i^n$ as the $n^{th}$-order space of uncertainty for player $i$, and $\Delta(X_i^n)$ represents the space of $(n+1)^{st}$-order beliefs for player $i$. Thus $\delta \in \Delta(X_i^n)$ is a measure for player $i$ over the strategies for player $j$ and the beliefs of player $j$ at every level up to and including level $n$.  The type spaces $T_i$ are closed subspaces
$$T_i \subseteq \prod_{n>0} \Delta(X^{n-1}_i),$$ said to satisfy common certainty of coherence, and the map $\lambda_i$ given by Kolmogorov extension can be shown to be a homeomorphism.  

\begin{rem}[Cylinder Sets]  Suppose $\delta_i \in T_i$ is a type. Suppose $B$ is a Borel subset of
$$X_i^n = X_j \times \Delta(X_j^0) \times \Delta(X_j^1) \times ... \times \Delta(X_j^{n-1}).$$
Then
$$\lambda_i(\delta_i)( \{ (t,\delta_j) \in X_j \times T_j \ | \ (t,\delta_j^1,...,\delta_j^n) \in B \} ) = \delta_i^{n+1}(B).$$
For $n=0$, this is the corresponding identity for the strategy marginal. This is by the definition of the Kolmogorov Extension in our setting. The measure $\lambda_i(\delta_i)$ is uniquely determined by its values on these cylinder sets.  The cylinder identity for sets of measure one extends to arbitrary subsets $B \subseteq X_i^n$. Indeed, let $p:X_j \times T_j \to X_i^n$ be the continuous truncation map
given by
$$p(t,\delta_j)=(t,\delta_j^1,\ldots,\delta_j^n),$$
and let $\nu=p_*\mu$.  Then
$$\mu(p^{-1}(B))=1 \Longleftrightarrow \nu(B)=1.$$
The reverse implication is immediate.  For the forward
implication, choose compact sets $K_m \subseteq p^{-1}(B)$
with $\mu(K_m)>1-1/m$.  Then $p(K_m)$ is a compact subset
of $B$ and
$$\nu(p(K_m)) \geq \mu(K_m)>1-1/m.$$
Thus $B$ contains a Borel set of full $\nu$-measure, as
desired.
\end{rem}

In particular we localized the notion of common certainty of coherence so that each 
$$T_i = \{ \delta_i = (\delta^1_i,\delta^2_i, \delta^3_i,...) \ | \ \forall n > 0 \ (\delta^1_i,...,\delta^n_i) \in H_i^n \}$$ where the closed sets $H_i^n$ consists of hereditarily coherent sequences.

We will need to similarly localize the notion of $\mathrm{E}$ and common belief in $\mathrm{E}$ by defining $$\mathrm{CB(E)}_i^{*,n} \subseteq X_i \times H_i^n$$ for each $i$ and $n$ and 
showing that for any $s \in X_i$ and type $\delta_i = (\delta_i^1,\delta_i^2,\delta_i^3,...) \in T_i$, for every $n>0$, $$(s,\delta_i) \in \mathrm{CB(E)}_i^n \Longleftrightarrow (s,\delta_i^1,...,\delta_i^n) \in \mathrm{CB(E)}_i^{*,n}.$$
Thus the type $\delta_i$ witnesses $s \in \mathrm{CB(E)}_{\mathrm{i}}$ if and only if $(s,\delta_i^1,...,\delta_i^n) \in \mathrm{CB(E)}_i^{*,n}$ for every $n>0$.

\begin{defn}[Local Version of Common Belief in E]\label{def:local-rcbr} We define
$$\mathrm{CB}(\mathrm{E})_i^{*,n} \subseteq X_i \times H_i^n \subseteq X_i \times (\Delta(X_i^0) \times \Delta(X_i^1) \times ... \times \Delta(X_i^{n-1}))$$
for $n\geq 1$, where $H_i^n$ is exactly the set of first $n$ coordinates of elements of $T_i$. For $n=1$ we define $\mathrm{CB}(\mathrm{E})_i^{*,1} \subseteq X_i \times \Delta(X_j)$ by
$$\mathrm{CB}(\mathrm{E})_\mathrm{i}^{*,1} = \mathrm{E}_\mathrm{i}.$$
Similarly we can define
$$\mathrm{CB}(\mathrm{E})_\mathrm{i}^{*,2} \subseteq X_\mathrm{i} \times \Delta(X_j) \times \Delta(X_j \times \Delta(X_i))$$
by
$$ \mathrm{CB}(\mathrm{E})_i^{*,2}
= \bigl\{ (s,\mu,\nu) \ | \ 
    (s,\mu)\in\mathrm{CB}(\mathrm{E})_i^{*,1} \ \wedge \ 
    \mu=\operatorname{marg}_{X_j}(\nu) \ \wedge \ 
    \nu(\mathrm{CB}(\mathrm{E})_j^{*,1})=1
    \bigr\} $$$$ = \bigl\{ (s,\mu,\nu) \bigm|
    (s,\mu)\in\mathrm{E}_i \ \wedge \ 
    \mu=\operatorname{marg}_{X_j}(\nu) \ \wedge \ 
    \nu(\mathrm{E}_j)=1
    \bigr\}.$$
For the general case $n\geq 2$, we define $\mathrm{CB}(\mathrm{E})_i^{*,n}$ to be the set of hereditarily coherent sequences $(s,\delta_i^1,...,\delta_i^n) \in X_i \times H_i^n$ with
$$(s,\delta_i^1,...,\delta_i^{n-1}) \in \mathrm{CB}(\mathrm{E})_i^{*,n-1}$$
satisfying
$$\delta_i^n(\mathrm{CB}(\mathrm{E})_j^{*,n-1}) = 1.$$
\end{defn}

\begin{rem} As a practical matter, note that for $n \geq 2$, if $(s,\delta_i^1,...,\delta_i^{n-1})$ is hereditarily coherent, and $\delta_i^n \in \Delta(X_i^{n-1})$ concentrates on coherent sequences of hereditarily coherent measures and coheres in that
$$\mbox{marg}_{X_i^{n-2}}(\delta_i^n) = \delta_i^{n-1},$$
then $(s,\delta_i^1,...,\delta_i^n)$ is hereditarily coherent.  In the definition above, concentration on the set $\mathrm{CB(E)}_j^{*,n-1}$ already implies concentration on such sequences, since 
$$\mathrm{CB(E)}_j^{*,n-1} \subseteq X_j \times H_j^{n-1}.$$ \end{rem}

\begin{lem}\label{lem:local-global-CB} Suppose $s \in X_i$ and $\delta_i = (\delta_i^1,\delta_i^2,\delta_i^3,...) \in T_i$. Then for every $n>0$,
$$(s,\delta_i) \in \mathrm{CB}(\mathrm{E})_i^n \Longleftrightarrow (s,\delta_i^1,...,\delta_i^n) \in \mathrm{CB}(\mathrm{E})_i^{*,n}.$$

\end{lem}
\begin{proof} By induction, simultaneously for the two players. For $n=1$ we have
$$\mbox{marg}_{X_j}(\lambda_i(\delta_i)) = \delta_i^1,$$
so both conditions say $(s,\delta_i^1) \in \mathrm{E}_i$.  Suppose the equivalence holds for $n-1$, where $n\geq 2$. The condition at stage $n$ is that $(s,\delta_i) \in \mathrm{CB}(\mathrm{E})_i^{n-1}$ and
$$\lambda_i(\delta_i)(\mathrm{CB}(\mathrm{E})_j^{n-1}) = 1.$$
By the induction hypothesis for player $j$,
$$\mathrm{CB}(\mathrm{E})_j^{n-1}
= \bigl\{ (t,\delta_j)\in X_j\times T_j  \ | \ 
(t,\delta_j^1,\ldots,\delta_j^{n-1})
\in\mathrm{CB}(\mathrm{E})_j^{*,n-1}
\bigr\}.$$
Thus, by the cylinder identity 
$$\lambda_i(\delta_i)(\mathrm{CB}(\mathrm{E})_j^{n-1}) = \delta_i^n(\mathrm{CB}(\mathrm{E})_j^{*,n-1}).$$
The induction hypothesis for player $i$ identifies the remaining condition with
$$(s,\delta_i^1,...,\delta_i^{n-1}) \in \mathrm{CB}(\mathrm{E})_i^{*,n-1}.$$
Since $\delta_i \in T_i$, its finite initial segments are hereditarily coherent.  The two conditions are therefore exactly those defining membership in $\mathrm{CB}(\mathrm{E})_i^{*,n}$.  \end{proof}

\end{document}